\documentclass[a4paper,12pt]{article}

\usepackage[numbers]{natbib}

\usepackage{amsmath,amsthm,amssymb,amsfonts,mathrsfs,graphicx,color,bbm,bm}
\usepackage{stmaryrd}
\usepackage{enumitem}

\usepackage[margin=2.5cm]{geometry}

\usepackage[bookmarksopen,hidelinks]{hyperref}

\newcommand{\E}{\mathbb{E}}
\newcommand{\R}{\mathbb{R}}

\newcommand{\N}{\mathbb{N}}
\newcommand{\Z}{\mathbb{Z}}
\renewcommand{\P}{\mathbb{P}}

\newcommand{\F}{\mathscr{F}}

\newcommand{\condparentheses}[2]{\left(#1\,\middle\vert\,#2\right)}

\newcommand{\condE}[2]{\mathbb{E}\condparentheses{#1}{#2}}

\newcommand{\set}[1]{\left\{#1\right\}}
\newcommand{\abs}[1]{\left\vert#1\right\vert}

\newcommand{\shortset}[1]{\{#1\}}
\newcommand{\bigset}[1]{\big\{#1\big\}}

\newcommand{\cointerval}[1]{\left[#1\right)} 

\newcommand{\indicatorofset}[1]{\mathbbm{1}_{#1}}
\newcommand{\indicator}[1]{\indicatorofset{\set{#1}}}

\newcommand{\union}{\cup}

\newcommand{\equalsd}{\overset{d}{=}}

\renewcommand{\phi}{\varphi}

\let\epsilon\varepsilon

\newcommand{\Exponential}{\mathrm{Exponential}}

\usepackage[nameinlink,capitalize]{cleveref}

\AddToHook{env/lemma/begin}{\crefalias{theorem}{lemma}}  \crefname{lemma}{Lemma}{Lemmas}
\AddToHook{env/proposition/begin}{\crefalias{theorem}{proposition}}  \crefname{proposition}{Proposition}{Propositions}
\AddToHook{env/corollary/begin}{\crefalias{theorem}{corollary}}  \crefname{corollary}{Corollary}{Corollaries}
\AddToHook{env/definition/begin}{\crefalias{theorem}{definition}}  \crefname{definition}{Definition}{Definitions}
\AddToHook{env/remark/begin}{\crefalias{theorem}{remark}}  \crefname{remark}{Remark}{Remarks}
\AddToHook{env/example/begin}{\crefalias{theorem}{example}}  \crefname{example}{Example}{Examples}

\newtheorem{theorem}{Theorem}[section]
\newtheorem{proposition}[theorem]{Proposition}
\newtheorem{lemma}[theorem]{Lemma}
\newtheorem{corollary}[theorem]{Corollary}

\theoremstyle{definition}
\newtheorem{definition}[theorem]{Definition}

\newtheorem{example}[theorem]{Example}

\newcommand{\textandreference}[2]{\texorpdfstring{\hyperref[#2]{#1\ref*{#2}}}{#1\ref*{#2}}}

\usepackage[nameinlink,capitalize]{cleveref}

\newcommand{\cadlag}{c\`adl\`ag}
\newcommand{\explosiontime}{\xi}

\title{Simple pure-jump strict local martingales from continuous-time Markov chains}
\author{Jesse Goodman}
\date{\today}

\begin{document}

\maketitle

\begin{abstract}
  We present simple examples of non-negative pure-jump local martingales that are not martingales.
  These examples are constructed as non-negative harmonic functions applied to continuous-time discrete-space Markov chains.
  We give a simple test for determining whether such a local martingale will form a martingale.
\end{abstract}

\section{Introduction}

Martingales are a central tool for studying random processes.
For instance, many probabilistic identities can be established by showing that a suitably-chosen functional of a process forms a martingale, and the dynamics of a random process can often be characterized by the fact that a certain class of functionals applied to it yield martingales.
Moreover, martingales offer natural mathematical techniques for sample-path or distributional properties, such as almost-sure convergence or hitting probabilities.

However, many standard operations on processes yield only local martingales.
For instance, in the study of stochastic differential equations (SDEs), It\^o's formula can be applied very generally without boundedness assumptions, but at the cost of yielding a local martingale rather than a martingale.
If this local martingale is indeed a true martingale, then consequences for expectations follow, so a considerable variety of techniques have been developed to guarantee that a given local martingale will be a martingale.

The reverse problem is to find examples of local martingales that are not martingales~-- in other words, strict local martingales.
A range of examples can be obtained via SDEs, with the most famous being the reciprocal of a three-dimensional Bessel process.
Strict local martingales have particular relevance to the study of financial markets and bubbles: see for instance \cite{DelbaenSchachermayer1995arbitrage,JacodShiryaev1998,ElwLiYor1999,Chybiryakov2007,PalProtter2010,Protter2013TheoryOfBubbles,KarKreNik2015StrictLocalBubbles,Li2017StrictLocal}.

It has also been of interest to construct strict local martingales with jumps.
Protter \cite{Protter2015StrictLocalMartingales} and Dandapani and Protter \cite{DandapaniProtter2020} construct examples starting from a continuous process by filtration shrinkage and filtration enlargment, although these construction can become somewhat technical.
Keller-Ressel \cite{KellerRessel2015SimpleExamples} constructs a much simpler continuous-space example with randomness driven by a jump process of infinite intensity, together with a drift; this example can be interpreted as a self-excited process.
Herdegen and Herrmann \cite{HerdegenHerrmann2016} study examples that follow a fixed continuous path up to a suitably-constructed random time, then make a single jump and remain constant thereafter.

This paper gives examples constructed in what is arguably the simplest possible way: by applying a non-negative harmonic function to a continuous-time discrete-space Markov chain with finite jump rates at each state.
Furthermore, we state a necessary and sufficient condition for when such a local martingale will form a martingale, in terms of $h$-transforms of the underlying Markov chain.
With a view to intuition and accessibility of the results, the proofs are given in detail, using only standard concepts from continuous-time Markov chains and basic results from real analysis.

\subsection{Main results}

Throughout, we use $(q_{ij})_{i,j\in S}$ to denote the transition rates for a continuous-time Markov chain $(X_t)_{t\geq 0}$ with \cadlag\footnote{Furthermore, we assume that the state space is equipped with the discrete topology. With this choice, a sample path is \cadlag\ if and only if there are times $0=t_0<t_1<\dotsb$ with $t_k\to\infty$ as $k\to\infty$ such that the sample path is constant on each interval $\cointerval{t_{k-1},t_k}$. In particular, the times $(t_k)$ cannot have a finite accumulation point. Thus the assumption of discrete-topology \cadlag\ paths rules out explosiveness, and will need to be weakened when we consider potentially explosive Markov chains in \Cref{s:Explosive}.} sample paths on countable state space $S$, with filtration given by $\F_t=\sigma(\set{X_s\colon 0\leq s\leq t})$ and $\P_i,\E_i$ the probability measure and expectation operator when the chain starts from state $i$.

By construction, transition rates must satisfy $q_{ij}\geq 0$ for all $i\neq j$ and $\sum_{j\in S} q_{ij} = 0$ for all $i\in S$.
We call $q_i = -q_{ii} = \sum_{j\neq i} q_{ij}$ the total jump rate from state $i$, which is required to be finite.
We note in advance that specifying $(q_{ij})_{i,j\in S}$ according to these constraints does not on its own guarantee the existence of a well-behaved process $(X_t)$ defined for all $t\geq 0$, because the resulting Markov chain may be \emph{explosive}: see \Cref{defn:Explosive}.
However, all of the following examples are non-explosive.

\begin{example}\label{ex:hfactorial}
  Take the state space $S=\Z_+$ with transition rates specified by
  \begin{equation*}
    q_{i,i+1} = i
    \quad\text{and}\quad
    q_{i,0} = i^2
  \end{equation*}
  and $q_{i,j}=0$ for all other $j\neq i$.
  Define $h\colon S\to\cointerval{0,\infty}$ by
  \begin{equation*}
    h(i) = \begin{cases}
      i! &\text{if }i\geq 1,\\
      0 &\text{if }i=0
      .
    \end{cases}
  \end{equation*}
\end{example}

\begin{example}[Birth-death chain]\label{ex:hSumOfFactorials}
  Take the state space $S=\Z_+$ with birth-death transition rates 
  \begin{equation*}
    q_{i,i+1}=i
    \quad\text{and}\quad
    q_{i,i-1}=i(i+1)
    .
  \end{equation*}
  Define $h\colon S\to\cointerval{0,\infty}$ by
  \begin{equation*}
    h(i) = \sum_{j=0}^i j!
    .
  \end{equation*}
\end{example}

\begin{example}\label{ex:PowersOfTwo}
  Take the state space $S=\Z_+$ with birth-death transition rates 
  \begin{equation*}
    q_{i,i+1}=\lambda_i = i^2
    \quad\text{and}\quad
    q_{i,i-1} = \mu_i = 2 i^2
    .
  \end{equation*}
  Define $h\colon S\to\cointerval{0,\infty}$ by
  \begin{equation*}
    h(i) = 2^i
    .
  \end{equation*}
\end{example}

\begin{proposition}\label{p:ExamplesNotMart}
  In each of \Cref{ex:hfactorial,ex:hSumOfFactorials,ex:PowersOfTwo}, $(X_t)_{t\geq 0}$ is a non-explosive continuous-time Markov chain, and $(h(X_t))_{t\geq 0}$ is a non-negative pure-jump local martingale that is not a martingale, under $\P_i$ for all $i\neq 0$.
\end{proposition}

All of these examples can be analyzed using the following necessary and sufficient condition.
To state it, let $f\colon S\to\R$ denote a real-valued function on $S$, and let $Q$ be the \emph{infinitesimal generator} given by
\begin{equation}\label{QfiDefinition}
  Qf(i) = \sum_{j\in S}q_{ij} f(j) = \sum_{j\in S\colon j\neq i} q_{ij} (f(j)-f(i))
  .
\end{equation}
That is, $Qf$ is itself a function on $S$.
If we identify functions with (infinite) column vectors indexed by $S$, then \eqref{QfiDefinition} coincides with the $i^\text{th}$ entry of the matrix-vector product $Qf$, where $Q$ means the (infinite) matrix with entries $q_{ij}$.
Note that for $Qf$ to be well-defined, we always require that the sums in \eqref{QfiDefinition} converge absolutely for each $i\in S$, and assumption involving $Qf$ will be taken to include this requirement.

We say that a function $h\colon S\to\R$ is \emph{harmonic} for the Markov chain if $Qh=0$.
When $h$ is a non-negative harmonic function, we will write 
\begin{equation*}
  S_{h+} = \set{i\in S\colon h(i)>0}
  .
\end{equation*}

\begin{theorem}\label{t:MartIffNonExplosive}
  Let $(X_t)_{t\geq 0}$ be a non-explosive Markov chain on state space $S$ with infinitesimal generator $Q$, and suppose that $h$ is a non-negative harmonic function for the Markov chain, i.e., $h\colon S\to\cointerval{0,\infty}$ and $Qh=0$.
  Then the local martingale $h(X_t)$ is a martingale under $\P_i$ for all $i\in S_{h+}$ if and only if the $h$-transformed jump rates
  \begin{equation}\label{qhij}
    q^{(h)}_{ij} = \begin{cases}
      \displaystyle{\frac{q_{ij} h(j)}{h(i)}} &\text{if }h(i)>0
      \\
      0 &\text{if }h(i)=0
    \end{cases}
  \end{equation}
  define a non-explosive Markov chain.
\end{theorem}

The idea of recognizing a strict local martingale via a breakdown in the corresponding $h$-transformed dynamics also features in analyses of continuous-space processes, see for instance [\citealp{DelbaenSchachermayer1995arbitrage}; \citealp{PalProtter2010}; \citealp[section~4]{KellerRessel2015SimpleExamples}].
For several kinds of dynamics, including It\^o SDEs, the $h$-transformed process will itself evolve according to a modified dynamics of the same kind, analogous to the modified transition rates \eqref{qhij}.
Continuous-time Markov chains are particularly intuitive because the resulting dynamics can fail in only one way, by being explosive.

\subsection{Outline of the paper}

For expository purposes, this paper reviews some standard facts about Markov chains and (local) martingales in Sections~\ref{s:MartLocMartMC} to \ref{s:hTransforms}.
An expert will find most of this material familiar, though we remark that some care is needed around boundedness in \Cref{s:hTransforms}, which is unnecessary for the function $h$ but crucial for the total jump rates, cf.\ \Cref{p:EiZhBoundedRates} versus \Cref{l:EiZhXttau}.

\Cref{s:MartLocMartMC} defines martingales and local martingales, and states a local-martingale formulation of a standard result for a function applied to a Markov chain.
\Cref{ss:DTLM_strict} gives an example showing that this local martingale can be strict even in discrete time, though only for signed examples.
\Cref{s:Explosive} discusses what it means for a Markov chain to be explosive.
\Cref{s:hTransforms} describes the $h$-transform as an operation on transition rates, and states a corresponding expectation-based formula when the Markov chain has bounded total jump rates.
\Cref{s:Proofs} uses a suitably stopped version of this formula to prove \Cref{t:MartIffNonExplosive}, and applies this result in \Cref{ex:hfactorial,ex:hSumOfFactorials,ex:PowersOfTwo} to prove \Cref{p:ExamplesNotMart}.

\section{Martingales and local martingales}\label{s:MartLocMartMC}

\begin{definition}
  On a probability space $(\Omega,\F,\P)$ with filtration $(\F_t)_{t\geq 0}$, a real-valued process $(M_t)_{t\geq 0}$ is a \emph{martingale} (with respect to $(\F_t)_{t\geq 0}$) if $(M_t)$ is $(\F_t)$-adapted; $M_t$ is integrable for each $t$; and
  \begin{equation*}
    \condE{M_t}{\F_s} = M_s \quad\text{a.s.}
  \end{equation*}
  for each $s<t$.
  
  $(M_t)_{t\geq 0}$ is a \emph{local martingale} (with respect to $(\F_t)_{t\geq 0}$) if there exists a sequence $(T_k)_{k=1}^\infty$ of $(\F_t)$-stopping times such that, for each $k$, the stopped process $(M_{t\wedge T_k})_{t\geq 0}$ is a martingale.
  Such a sequence $(T_k)_{k=1}^\infty$ is called a \emph{reducing sequence} for the local martingale.
\end{definition}

\subsection{Local martingales from Markov chains}

Given a Markov chain $(X_t)_{t\geq 0}$ and a function $f\colon S\to\R$ defined on the state space, there is a standard way to construct a martingale out of the process $(f(X_t))_{t\geq 0}$, at least provided that $f$ is sufficiently well-behaved.
The following result, whose proof is left to the reader, avoids extra assumptions on $f$ but yields a local martingale instead of a martingale.

\begin{proposition}
  Let $(X_t)_{t\geq 0}$ be a non-explosive continuous-time Markov chain (with respect to a filtration $(\F_t)_{t\geq 0}$) with transition rates $(q_{ij})_{i,j\in S}$ and infinitesimal generator $Q$.
  Let $f\colon S\to\R$ be any function such that $Qf$ is defined, i.e., such that the series \eqref{QfiDefinition} defining $Qf(i)$ converges absolutely for each $i\in S$.
  Then
  \begin{equation*}
    f(X_t) - f(X_0) - \int_0^t Qf(X_s)\,ds
  \end{equation*}
  defines a local martingale with respect to $(\F_t)_{t\geq 0}$.
  Moreover, with $S_{f,k}=\shortset{i\in S\colon q_i\abs{f(i)} + \abs{Q\abs{f}(i)} \leq k}$, the exit times $T_k=\inf\set{t\geq 0\colon X_t\notin S_{f,k}}$ form a reducing sequence.
\end{proposition}
\noindent
Here $Q\abs{f}(i)$ means $Qg(i)$ where $g(i)=\abs{f(i)}$ for all $i$.

Although local martingales are used primarily in continuous time, a similar result can be stated in discrete time.

\begin{proposition}
  Let $(X_t)_{t\geq 0}$ be a discrete-time Markov chain (with respect to a filtration $(\F_n)_{n\in\Z_+}$) with transition probabilities $(p_{ij})_{i,j\in S}$ and transition matrix $P$.
  Let $f\colon S\to\R$ be such that $Pf(i)=\sum_{j\in S}p_{ij} f(j)$ converges absolutely for each $i\in S$.
  Then
  \begin{equation*}
    f(X_n) - f(X_0) - \sum_{j=0}^{n-1} (Pf(X_j)-f(X_j))
  \end{equation*}
  defines a discrete-time local martingale with respect to $(\F_n)_{n=0}^\infty$.
  Moreover, with $S^{\mathrm{disc}}_{f,k}=\shortset{i\in S\colon P\abs{f}(i)\leq k}$, the exit times $T_k=\inf\set{n\in\Z_+\colon X_n\notin S^{\mathrm{disc}}_{f,k}}$ form a reducing sequence.
\end{proposition}

Note that in both results, the term $f(X_0)$ cannot be omitted when $X_0$ follows a general initial distribution, as there is no guarantee that $f(X_0)$ will be integrable.
We can ensure this integrability by taking deterministic initial conditions.
In particular, we see that the harmonic functions $h$ with $Qh=0$ (or in discrete time, with $Ph=h$) are exactly the ones that make $h(X_t)$ into a local martingale under $\P_i$ for each $i\in S$.

However, even with a deterministic initial state, integrability can be lost after two jumps.

\subsection{A discrete-time strict local martingale}\label{ss:DTLM_strict}

\begin{example}\label{ex:DTLM}
  Let $Y$ be a $\Z_+$-valued random variable with $\E(Y)=\infty$.
  On the state space $S=\set{(n,v)\colon n=v=0\text{ or }n=1,v\in\Z_+\text{ or }n=2,v\in\Z}$, let $(X_n)_{n=0}^\infty$ follow the transition probabilities
  \begin{equation*}
    \begin{aligned}
      &\qquad\qquad&
      p_{(0,0),(1,y)}&=\P(Y=y)
      , 
      \\&&
      p_{(1,y),(2,y)}=p_{(1,y),(2,-y)}&=\tfrac{1}{2}
      ,
      &&\qquad y\in\Z_+, \, z\in\Z
      ,
      \\&&
      p_{(2,z),(2,z)}&=1
      ,
    \end{aligned}
  \end{equation*}
  and $p_{ij}=0$ otherwise, with starting state $X_0=(0,0)$.
  Define $h\colon S\to\R$ by 
  \begin{equation*}
    h(n,v) = \begin{cases}
      0 & \text{if }n\in\set{0,1},\\
      v & \text{if }n=2
      .
    \end{cases}
  \end{equation*}
  It is readily verified that $Ph(i)=h(i)$ for all $i\in S$, and therefore $(h(X_n))_{n=0}^\infty$ forms a local martingale.
  However, $h(X_2)$ fails to be (absolutely) integrable, and therefore $(h(X_n))_{n=0}^\infty$ is not a martingale.
  
  To see this, write $X_n=(n,V_n)$ a.s.\ for $n=1,2$.
  The Markov chain is constructed so that $(V_1,V_2) \equalsd (Y,BY)$ in joint distribution, where $B$ is independent of $Y$ with $\P(B=+1)=\P(B=-1)=\frac{1}{2}$.
  The fact that $h(X_n)$ is a local martingale is a manifestation of the fact that for each $y\in\Z_+$, $\condE{BY}{Y=y}=0=h(1,y)$.
  However, $BY$ is not absolutely integrable and the expectation $\E(BY)$ does not exist, so it is invalid to conclude that $\condE{BY}{Y} \overset{?}{=} h(1,Y)$.
  
  In matrix terms, we have $Ph(i)=h(i)$ for all $i$, and the sum defining $Ph(i)$ converges absolutely, but $(P^2)h(0,0)$ is undefined.
  In particular, we cannot rely on associativity to claim $(P^2) h \overset{?}{=} P(Ph) = Ph=h$.
  
  The reducing sequence $T_k = \inf\set{n\colon P\abs{h}(X_n)>k}$ can be expressed as
  \begin{equation*}
    T_k = \begin{cases}
      1 &\text{on }\set{V_1>k},\\
      \infty &\text{on }\set{V_1\leq k}
      .
    \end{cases}
  \end{equation*}
  Essentially, the stopped process $(h(X_{n\wedge T_k}))_{n=0}^\infty$ has the effect of replacing $Y$ by the truncated distribution $Y\indicator{Y\leq k}$, which restores integrability and allows the valid conclusion $\condE{V_2\indicator{\abs{V_2}\leq k}}{V_1}=0$ a.s.
\hfill$\blacksquare$\end{example}

The discrete-time \Cref{ex:DTLM}, though simple, is not particularly satisfying: it relies upon signedness, and could have been averted by integrability assumptions.
The following result implies that all discrete-time examples have this form, and so we must look to continuous time for more interesting examples.
\begin{proposition}
  Let $(M_n)_{n=0}^\infty$ be a discrete-time local martingale.
  \begin{enumerate}[label=(\alph*)]
    \item\label{item:DTLMintegrable}
    If $M_n$ is integrable for each $n$, then $(M_n)$ is a martingale.
    \item\label{item:DTLMnonnegative}
    If $M_n\geq 0$ for all $n$, then $(M_n)$ is a martingale.
  \end{enumerate}
\end{proposition}

This statement follows immediately as a special case of \cite[Theorem~2]{JacodShiryaev1998}, but the proof is short and included for completeness.

\begin{proof}
  Fix a reducing sequence $(T_k)_{k=1}^\infty$, and consider the limit $k\to\infty$ with $n$ fixed, so that $M_{n\wedge T_k}\to M_n$ a.s.\ for each $n\in\Z_+$.
  For part~\ref{item:DTLMintegrable}, the bound $\abs{M_{n\wedge T_k}} \leq \sum_{i=0}^n \abs{M_i}$ allows us to apply the Dominated Convergence Theorem, so $M_{n\wedge T_k}\to M_n$ in $\mathcal{L}^1$ as $k\to\infty$.
  Conditional expectations preserve $\mathcal{L}^1$ convergence, so $\condE{M_{(n+1)\wedge T_k}}{\F_n} \overset{\mathcal{L}^1}{\longrightarrow} \condE{M_{n+1}}{\F_n}$, and since $(M_{n\wedge T_k})$ forms a martingale by construction, this says that $M_{n\wedge T_k} \overset{\mathcal{L}^1}{\longrightarrow} \condE{M_{n+1}}{\F_n}$.
  $\mathcal{L}^1$ limits are unique up to a.s.\ equality, so $\condE{M_{n+1}}{\F_n}=M_n$ a.s., as required.
  
  For part~\ref{item:DTLMnonnegative}, Fatou's Lemma shows that $\E(M_n)\leq\liminf_{k\to\infty}\E(M_{n\wedge T_k})=\E(M_0)$, and $M_0$ is necessarily integrable since it is the initial value for the martingale $(M_{n\wedge T_k})_{n=0}^\infty$, for any choice of $k$.
  Thus part~\ref{item:DTLMintegrable} applies and shows that $(M_n)$ is a martingale.
\end{proof}

\section{Explosiveness for continuous-time Markov chains}\label{s:Explosive}

From a fixed state $i\in S$, the transition rates $(q_{ij})_{j\in S}$ can be chosen arbitrarily provided only that $q_{ij}\geq 0$ for $j\neq i$ and that the total jump rate $q_i = \sum_{j\neq i} q_{ij}$ is finite.
These transition rates then determine the evolution of the Markov chain in a standard way: starting from state $i$ with $q_i>0$, the chain remains there for an exponentially distributed time with rate $q_i$, then jumps to a new state according to probabilities $(q_{ij}/q_i)_{j\in S\setminus{i}}$, whereupon the process restarts.
(If $q_i=0$, the process remains at $i$ forever.)
Thus there are sequences of states $(X^{(\mathrm{jump})}_k)_{k=0}^\infty$ and times $(T^{(\mathrm{jump})}_k)_{k=0}^\infty$ such that $(X^{(\mathrm{jump})}_k)_{k=0}^\infty$ forms a discrete-time Markov chain and, conditional on $(X^{(\mathrm{jump})}_k)_{k=0}^\infty$, the times are defined recursively by 
\begin{equation*}
  T^{(\mathrm{jump})}_{k+1} \equalsd T^{(\mathrm{jump})}_k + \Exponential(\text{rate }q_{X^{(\mathrm{jump})}_k})
  ,
\end{equation*}
with each exponential time chosen conditionally independently.
(We interpret a rate-0 exponential random variable to be identically infinite, so if $X^{(\mathrm{jump})}_k$ has reached a state $i$ with $q_i=0$ then $T^{(\mathrm{jump})}_\ell=\infty$ for all $\ell\geq k+1$.)
The continuous-time process can then be defined by
\begin{equation}\label{XtFromJumps}
  X_t = X^{(\mathrm{jump})}_k\quad\text{if }T^{(\mathrm{jump})}_k \leq t < T^{(\mathrm{jump})}_{k+1}
  ,
\end{equation}
and the memoryless property of the exponential distribution gives rise to the Markov property for $(X_t)_{t\geq 0}$.
Conversely, the random variable $T^{(\mathrm{jump})}_k$ can be recovered from the process as the time of the $k^\text{th}$ jump, possibly $\infty$ if the process makes fewer than $k$ jumps.

However, for this setup to fully determine $(X_t)_{t\geq 0}$, we need $T^{(\mathrm{jump})}_k\to\infty$ as $k\to\infty$.
\begin{definition}\label{defn:Explosive}
  Define the \emph{explosion time}
  \begin{equation*}
    \explosiontime = \lim_{k\to\infty} T^{(\mathrm{jump})}_k = \sup\bigset{T^{(\mathrm{jump})}_k\colon k\in\Z_+}
    .
  \end{equation*}
  We call a continuous-time Markov chain \emph{explosive} if $\P_i(\explosiontime<\infty)>0$ for some $i\in S$.
\end{definition}
Strictly speaking, we should describe explosiveness as a property of the transition rates $(q_{ij})$.
Indeed, on the event $\set{\explosiontime<\infty}$, the definition \eqref{XtFromJumps} does not determine the value of $X_t$ for $t\geq\explosiontime$, and if this event has positive probability then the distribution of the process $(X_t)_{t\geq 0}$ is not fully specified.

For definiteness, we can suppose that an explosive Markov chain is augmented with a designated ``cemetery'' state $\Delta\notin S$, and we can define $X_t = \Delta$ for all $t\geq\explosiontime$.
Then the resulting process satisfies the Markov property, though it now takes values in $S\union\set{\Delta}$ rather than $S$, and we should topologize $S\union\set{\Delta}$ as the one-point compactification of $S$ in order to maintain \cadlag\ sample paths.

We remark that other extensions are possible while retaining the Markov property: for instance, we can declare that at time $\explosiontime$, the chain is immediately reset to a designated state $i_0\in S$, and thereafter evolves as normal, perhaps exploding and being reset repeatedly. 
Further exotic possibilities exist.
However, these options cannot be distinguished on the basis of the transition rates $(q_{ij})_{i,j\in S}$ alone.
For this reason and others, it is often desirable to exclude explosive Markov chains from consideration. 

For the purposes of this paper, we will avoid such issues by considering a potentially explosive Markov chain only up to certain stopping times strictly smaller than $\explosiontime$.
One possibility is to use the jump times $T^{(\mathrm{jump})}_k$ themselves.
A better option is to use hitting times, so that the stopped process will itself form a continuous-time Markov chain.
Define
\begin{equation}\label{taurDefinition}
  S_r=\set{i\in S\colon q_i \leq r}
  ,\qquad
  \tau_r = \inf\set{t\colon X_t\notin S_r}
  ,
\end{equation}
i.e., $\tau_r$ is the first time the chain reaches a state of total jump rate exceeding $r>0$.
\begin{lemma}\label{l:StoppedAttaur}
  The stopped process $Y^{(\leq r)}_t = X_{t\wedge\tau_r}$ forms a Markov chain with transition rates
  \begin{equation*}
    q_{ij}^{(\leq r)} = \indicator{i\in S_r}q_{ij}
    .
  \end{equation*}
  Moreover the total jump rates are bounded, $q_i^{(\leq r)} \leq r$.
\end{lemma}
\noindent
The proof is immediate from the construction of a Markov chain by successive jumps.

By the next result, the stopping times $\tau_r$ provide an equivalent test for explosiveness.
\begin{lemma}\label{l:ExplosiveViataur}
  For a continuous-time Markov chain (explosive or not), 
  \begin{equation*}
    \explosiontime = \lim_{r\to\infty} \tau_r = \sup_r \tau_r
    \qquad\text{$\P_i$-a.s. for all $i\in S$}
  \end{equation*}
\end{lemma}
\noindent
We defer the (short) proof until later.

\section{\texorpdfstring{$h$}{h}-transforms}\label{s:hTransforms}

\subsection{In general}

We begin by noting that whenever $h$ is a non-negative harmonic function, the formula \eqref{qhij} yields valid transition rates, possibly explosive, with the same total jump rates as the original chain.

\begin{lemma}
  Given any transition rates $(q_{ij})_{i,j\in S}$ (explosive or not) and $h\colon S\to\cointerval{0,\infty}$ satisfying $Qh=0$, the $h$-transformed transition rates $(q_{ij}^{(h)})_{i,j\in S}$ from \eqref{qhij} are also well-formed transition rates, and $q_i^{(h)}=q_i$ for all $i\in S_{h+}$.
\end{lemma}
\begin{proof}
  The sign condition, $q_{ij}^{(h)}\geq 0$ for all $j\neq i$, holds by construction, and the conclusions hold trivially when $h(i)=0$.
  When $h(i)\neq 0$,
  \begin{equation*}
    \sum_{j\in S} q_{ij}^{(h)} = \frac{\sum_{j\in S} q_{ij}h(j)}{h(i)} = \frac{Qh(i)}{h(i)} = 0
    ,
  \end{equation*}
  so $(q_{ij}^{(h)})$ are well-formed transition rates.
  A similar calculation with a sum over $j\neq i$ shows that $q_i^{(h)}=q_i$, or note directly from \eqref{qhij} that $q_i^{(h)}=-q_{ii}^{(h)}=-q_{ii} = q_i$.
\end{proof}

We can describe the $h$-transformed dynamics, starting from a state $i$ with $h(i)>0$ and $q_i>0$, as follows: the $h$-transformed chain waits for an exponential time with the same rate $q_i$, then jumps to a new state $j\neq i$ with probability proportional to $\frac{q_{ij}}{q_i} h(j)$.
In other words, the jump probabilities are size-biased according to the factor $h(j)$, relative to the original jump probabilities $\frac{q_{ij}}{q_i}$.

In principle, we could carry out this single-jump size-biasing using any non-negative function with suitable summability assumptions.
The key reason for considering a harmonic function with $Qh=0$ is that the size-biasing interpretation can be propagated to statements about the entire process.
We will do this first for chains with bounded total jump rates, which guarantees that the $h$-transformed transition rates define a non-explosive Markov chain.

\subsection{When total jump rates are bounded}

Suppose $(N_t)_{t\geq 0}$ is a Poisson process of rate $r>0$, and suppose $(D_n)_{n=0}^\infty$ is a discrete-time Markov chain on $S$ with transition matrix $\tilde{P}$.
Then $(D_{N_t})_{t\geq 0}$ forms a continuous-time Markov chain with infinitesimal generator
\begin{equation}\label{QrPminusI}
  Q = r(\tilde{P}-I)
\end{equation}
and bounded total jump rates $q_i = r(1-\tilde{p}_{ii})$.

The reverse is also true: given $r>0$ and transition rates with total jump rates bounded by $q_i\leq r$ for all $i$, there is a transition matrix $\tilde{P}$ uniquely defined by \eqref{QrPminusI}, and the continuous-time Markov chain can be identified as
\begin{equation}\label{XtDNt}
  (X_t)_{t\geq 0} \equalsd (D_{N_t})_{t\geq 0}
\end{equation} 
up to equality in distribution (as a process).

This representation has convenient consequences.
A continuous-time Markov chain with bounded total jump rates is always non-explosive: the process $(D_{N_t})_{t\geq 0}$ makes at most $N_t$ jumps by time $t$ (strict inequality being possible when $q_i<r$ and $\tilde{p}_{ii}>0$) and this number is finite a.s.
A similar observation proves \Cref{l:ExplosiveViataur}.
\begin{proof}[Proof of \Cref{l:ExplosiveViataur}]
  The limit and supremum coincide by monotonicity.
  
  Necessarily $\explosiontime \leq \sup_r \tau_r$ because if the Markov chain has visited only finitely many states by some time $t$, the maximum total jump rates among those states will be finite.
  (In detail: if $\explosiontime>t$ then $\tau_r>t$ for sufficiently large $r$; this holds for all $t$, which proves $\sup_r \tau_r \geq \explosiontime$.)
  
  In the other direction, the process $(X_{t\wedge\tau_r})$ from \Cref{l:StoppedAttaur} has bounded total jump rates and therefore makes finitely many jumps by time $t$, almost surely.
  Therefore $\explosiontime\geq t\wedge\tau_r$ a.s.\ for each $t$ and $r$, and taking the supremum (which may be taken over $t,r\in\N$, say, to ensure countability) gives $\explosiontime \geq \sup_r \tau_r$ a.s.
\end{proof}

The representation \eqref{QrPminusI}--\eqref{XtDNt} is convenient also because infinite matrices with non-negative entries can be manipulated with usual matrix multiplication, without no additional summability assumptions.
In particular, associativity $A(BC)=(AB)C$ holds, because the $i,j$ entry of the product can be unambiguously interpreted as the double sum $\sum_{k,\ell} A_{ik}B_{k\ell}C_{\ell j}$ by Tonelli's theorem for sums; cf.\ \Cref{ex:DTLM} for a counterexample when non-negativity is dropped.

Write $Q^{(h)}$ and $P_t^{(h)}$ for the infinitesimal generator and transition probability matrix associated to the transition rates $(q^{(h)}_{ij})_{i,j\in S}$, and write $H$ for the diagonal matrix with diagonal entries $h(i)$.

\begin{proposition}\label{p:HPthBoundedRates}
  Suppose $\sup\set{q_i\colon i\in S} < \infty$ and $h\colon S\to\cointerval{0,\infty}$ is a non-negative harmonic function, $Qh=0$.
  Then 
  \begin{equation}\label{HPtIdentity}
    H P_t^{(h)} = P_t H
    \quad\text{for all $t$}
    .
  \end{equation}
\end{proposition}

\begin{proof}
  Take the representation \eqref{QrPminusI}--\eqref{XtDNt} for some fixed $0<r<\infty$ such that $q_i\leq r$ for all $i\in S$.
  Then $\tilde{P}h=h$, i.e., $h$ is harmonic for the discrete-time chain, and so
  \begin{equation*}
    \tilde{p}^{(h)}_{ij} = \begin{cases}
      \displaystyle{\frac{\tilde{p}_{ij} h(j)}{h(i)}} &\text{if }h(i)>0,\\
      1 &\text{if $h(i)=0$ and $j=i$},\\
      0 &\text{if $h(i)=0$ and $j\neq i$}
      ,
    \end{cases}
  \end{equation*}
  defines valid entries for a discrete-time transition matrix $\tilde{P}^{(h)}$.
  It is readily verified that 
  \begin{equation}
    \label{QhFromPtildeh}
    Q^{(h)}=r(\tilde{P}^{(h)} - I)
    ,
  \end{equation}
  i.e., $h$-transforming commutes with the representation \eqref{QrPminusI}.
  Furthermore $H\tilde{P}^{(h)} = \tilde{P}H$, and iterating yields
  \begin{equation*}
    H(\tilde{P}^{(h)})^n = \tilde{P}^n H
    \quad\text{for all }n\in\Z_+
    .
  \end{equation*}
  
  The representation \eqref{QrPminusI}--\eqref{XtDNt} implies that $P_t$ may be computed as a sum
  \begin{equation*}
    P_t = \sum_{n=0}^\infty \frac{e^{-rt} \tilde{P}^n}{n!}
    ,
  \end{equation*}
  corresponding to the possible values for $N_t$.
  By \eqref{QhFromPtildeh}, the same relation holds between $P_t^{(h)}$ and $\tilde{P}^{(h)}$.
  Both sums have non-negative entries, so multiplication by $H$ can be computed termwise:
  \begin{equation*}
    H P^{(h)}_t = \sum_{n=0}^\infty \frac{e^{-rt} H(\tilde{P}^{(h)})^n}{n!}
    = \sum_{n=0}^\infty \frac{e^{-rt} \tilde{P}^n H}{n!}
    = P_t H
    .
    \qedhere
  \end{equation*}
\end{proof}

We next state a consequence of \Cref{p:HPthBoundedRates} expressed in terms of the corresponding processes.
Let $\P_i^{(h)},\E_i^{(h)}$ denote probability measure and expectation when the Markov chain $(X_t)_{t\geq 0}$ follows the transition rates $q_{ij}^{(h)}$.
Note that although we have written $Q^{(h)},P_t^{(h)},\P_i^{(h)},\E_i^{(h)}$ for rate- and probability-based objects, we do not apply the notation $^{(h)}$ to the process $(X_t)$.
This reflects the fact that $h$-transforming is a change-of-measure operation, and cannot generally be interpreted as a pointwise operation applied to a sample path.

\begin{proposition}\label{p:EiZhBoundedRates}
  Suppose $\sup\set{q_i\colon i\in S} < \infty$ and $h\colon S\to\cointerval{0,\infty}$ is a non-negative harmonic function, $Qh=0$.
  Then
  \begin{equation}\label{EiZhX}
    \E_i\!\left( \big. Z h(X_t) \right) = h(i) \, \E^{(h)}_i\!\bigl(Z\bigr)
  \end{equation}
  for all $i\in S$, all $t\geq 0$, and all non-negative $\F_t$-measurable random variables $Z$.
\end{proposition}
\noindent
The formula \eqref{EiZhX} is often presented as a formula for the $h$-transformed expectation,
\begin{equation*}
  \E^{(h)}_i\!\bigl(Z\bigr) = \frac{\E_i\!\left( \big. Z h(X_t) \right)}{h(i)}
  ,
\end{equation*}
provided that $h(i)>0$.
This is not a substantial restriction, because if $h(i)=0$ then $\P_i(h(X_t)=0\text{ for all }t\geq 0)=1$.

\begin{proof}
  We first prove the identity \eqref{EiZhX} for a finite product $Z=f_1(X_{t_1})\dotsb f_n(X_{t_n})$, where $0<t_1<\dotsb<t_n=t$ and $f_1,\dotsc,f_n$ are non-negative functions.
  That is, we will prove 
  \begin{equation}\label{ProdOffsInduction}
    \E_i\!\left( \big. f_1(X_{t_1}) \dotsb f_n(X_{t_n}) h(X_{t_n}) \right) = h(i) \, \E_i^{(h)}\!\!\left( \big. f_1(X_{t_1}) \dotsb f_n(X_{t_n}) \right)
  \end{equation}
  by induction on $n$.
  
  For the base case $n=1$, note that $\E_i\!\left( \big.f(X_t)h(X_t) \right)$ is the $i^\text{th}$ entry of $P_t g$, where we identify the function $g(i)=f(i)h(i)$ with the column vector $Hf$.
  By \Cref{p:HPthBoundedRates},
  \begin{align*}
    P_t H f = H P_t^{(h)} f
  \end{align*}
  and comparing the $i^\text{th}$ entries gives $\E_i\!\left( \big.f(X_t)h(X_t) \right) = h(i) \, \E_i^{(h)}\!\left( \big. f(X_t) \right)$, as required.
  
  For the induction step, abbreviate $s=t_{n+1}-t_n$ and condition on $\F_{t_n}$ to obtain
  \begin{align*}
    \E_i\!\left( f_1(X_{t_1}) \dotsb f_{n+1}(X_{t_{n+1}}) \right) &= \E_i\!\left( f_1(X_{t_1}) \dotsb f_n(X_{t_n}) \, \E_i\!\condparentheses{f_{n+1}(X_{t_{n+1}}) h(X_{t_{n+1}}) }{\F_{t_n}} \right)
    \\&
    = \E_i\!\left( \big.f_1(X_{t_1}) \dotsb f_n(X_{t_n}) [P_s Hf_{n+1}](X_{t_n}) \right)
    \\&
    = \E_i\!\left( f_1(X_{t_1}) \dotsb f_n(X_{t_n}) [H P_s^{(h)} f_{n+1}](X_{t_n}) \right)
    \\&
    = \E_i\!\left( f_1(X_{t_1}) \dotsb f_n(X_{t_n}) h(X_{t_n}) P_s^{(h)} f_{n+1}(X_{t_n}) \right)
    \\&
    = h(i) \, \E_i^{(h)}\!\left( f_1(X_{t_1}) \dotsb f_n(X_{t_n}) P_s^{(h)}f_{n+1}(X_{t_n}) \right)
  \end{align*}
  where the last step uses the induction hypothesis with $g(i) = f_n(i) P^{(h)}_s f_{n+1}(i)$ in place of $f_n$.
  Reversing the conditioning,
  \begin{align*}
    \E_i\!\left( f_1(X_{t_1}) \dotsb f_{n+1}(X_{t_{n+1}}) \right) &= h(i) \, \E_i^{(h)}\!\left( f_1(X_{t_1}) \dotsb f_n(X_{t_n}) \E_i^{(h)}\condparentheses{f(X_{t_{n+1}})}{\F_{t_n}} \right)
    \\&
    = h(i) \, \E_i^{(h)}\!\left( f_1(X_{t_1}) \dotsb f_n(X_{t_n}) f_{n+1}(X_{t_{n+1}}) \right)
    \!
    ,
  \end{align*}
  which proves \eqref{ProdOffsInduction} for $n+1$ and completes the proof by induction.
  
  The extension from \eqref{ProdOffsInduction} to a general non-negative $\F_t$-measurable $Z$, as in \eqref{EiZhX}, uses standard approximation arguments and is omitted.
\end{proof}

\section{Proofs of the main results}\label{s:Proofs}

\subsection{Proof of \texorpdfstring{\Cref{t:MartIffNonExplosive}}{Theorem \ref*{t:MartIffNonExplosive}}}

The proof compares to the bounded-rate case, using the stopping times $\tau_r$ from \eqref{taurDefinition}.

\begin{lemma}\label{l:EiZhXttau}
  Let $h$ be a non-negative harmonic function and let $r<\infty$.
  Then 
  \begin{equation}\label{EiZhXttauRearranged}
    \E_i\!\left( \big. Z h(X_{t\wedge\tau_r}) \right) = h(i) \, \E^{(h)}_i\!\bigl( Z \bigr)
    .
  \end{equation}
  for all $i\in S$ and all bounded $\F_{t\wedge \tau_r}$-measurable random variables $Z$.
\end{lemma}
\begin{proof}
  Recall the stopped process $Y^{(\leq r)}_t = X_{t\wedge\tau_r}$ from \Cref{l:StoppedAttaur}.
  Writing $Q^{(\leq r)}$ for its infinitesimal generator, we have $Q^{(\leq r)}h(i) = \indicator{i\in S_r} Qh(i)$ and so the function $h$ is harmonic for the Markov chain $(Y^{(\leq r)}_t)_{t\geq 0}$ also.
  Moreover the requirement for $Z$ to be $\F_{t\wedge \tau_r}$-measurable is exactly the requirement for $Z$ to be measurable with respect to the $\sigma$-algebra $\F_t^{(\leq r)}=\sigma\bigl( \bigset{Y^{(\leq r)}_s\colon 0\leq s\leq t} \bigr)$ generated by the stopped process.
  Thus \eqref{EiZhXttauRearranged} follows as an application of \Cref{p:EiZhBoundedRates}.
\end{proof}

\begin{corollary}\label{hXtFatouBound}
  Under the same assumptions,
  \begin{equation*}
    \E_i(h(X_t)) \leq h(i)
    .
  \end{equation*}
\end{corollary}
\begin{proof}
  Apply \Cref{l:EiZhXttau} with $Z=1$.
  By the assumption of non-explosiveness, $\tau_r\to\infty$ and hence $h(X_{t\wedge\tau_r})\to h(X_t)$ as $r\to\infty$, $\P_i$-a.s.
  The result follows by Fatou's Lemma.
\end{proof}

\begin{proof}[Proof of \Cref{t:MartIffNonExplosive}]
  \Cref{hXtFatouBound} shows that $h(X_t)$ is $\P_i$-integrable for all $t$ and $i$, and $h(X_t)$ is $\F_t$-measurable by construction.
  
  Apply \Cref{l:EiZhXttau} with $Z = Z_r = \indicator{\tau_r > t}$ to conclude that
  \begin{equation*}
    \E_i\!\left( \big. h(X_{t\wedge\tau_r}) \indicator{\tau_r > t} \right) = \E_i\!\left( \big. h(X_t) \indicator{\tau_r > t} \right) = h(i) \, \P^{(h)}_i(\tau_r > t)
  \end{equation*}
  The underlying chain is non-explosive by assumption, so \Cref{l:ExplosiveViataur} yields $\tau_r\to\infty$ and hence $\indicator{\tau_r\geq t}\to 1$ as $r\to\infty$, $\P_i$-a.s.\ for all $i$.
  Since $h(X_t)$ is $\P_i$-integrable by \Cref{hXtFatouBound}, we can apply the Dominated Convergence Theorem to conclude that
  \begin{equation}\label{EihXthiP}
    \E_i( h(X_t) ) = h(i) \lim_{r\to\infty} \P_i^{(h)}(\tau_r > t) = h(i) \, \P_i^{(h)}(\explosiontime \geq t)
    ,
  \end{equation}
  where the last equality uses \Cref{l:ExplosiveViataur} and continuity of probability.
  
  If the $h$-transformed chain is non-explosive, the last probability is 1 and $\E_i(h(X_t))=h(i)$ for all choices of $i$ and $t$.
  In semigroup notation, $P_t h=h$ for all $t$.
  By the Markov property, we can then conclude that for $0\leq s\leq t$,
  \begin{equation*}
    \E_i\!\condparentheses{h(X_t)}{\F_s} = P_{t-s} h(X_s) = h(X_s) \qquad\text{$\P_i$-a.s.}
    ,
  \end{equation*}
  verifying the martingale property.
  
  Otherwise, suppose $\P_i^{(h)}(\explosiontime < \infty)>0$ for some $i$.
  Then $\P_i^{(h)}(\explosiontime<t)>0$ for all $t$ large enough (and indeed, this holds for all $t>0$ by general CTMC reasoning).
  Necessarily $i$ is not an absorbing state for the $h$-transformed chain, so $h(i)>0$ and \eqref{EihXthiP} shows that $\E_i(h(X_t))<h(i)$.
  In particular, $(h(X_t))_{t\geq 0}$ cannot be a martingale under $\P_i$.
\end{proof}

\subsection{Proof of \texorpdfstring{\Cref{p:ExamplesNotMart}}{Proposition \ref*{p:ExamplesNotMart}}}

\begin{proof}
  In all examples, it is readily verified that $Qh=0$, so that $h$ is a non-negative harmonic function and $(h(X_t))_{t\geq 0}$ is a local martingale.
  Moreover, the Markov chains are guaranteed to reach the absorbing state 0 after an a.s.\ finite number of jumps: indeed a standard hitting probability analysis for $0<i\leq j$ gives $\P_i(\text{hit $j$ before 0}) = \frac{h(i)-h(0)}{h(j)-h(0)}$, which vanishes as $j\to\infty$ for $i\neq 0$ fixed.
  In particular, the Markov chains are non-explosive.
  
  By \Cref{t:MartIffNonExplosive}, it suffices to show that the $h$-transformed chains are explosive.
  For \Cref{ex:hfactorial}, the transition rates \eqref{qhij} simplify to leave only one non-trivial transition
  \begin{equation*}
    q^{(h;\,\text{\textandreference{Ex}{ex:hfactorial}})}_{i,i+1} = \frac{i\cdot (i+1)!}{i!} = i(i+1)
    .
  \end{equation*}
  Thus, started from any non-zero state $i\geq 1$, a Markov chain following the $h$-transformed transition rates will always visits all the states $i,i+1,i+2,\dotsc$ in sequence, spending an expected time $\frac{1}{k(k+1)}$ in state $k\geq i$.
  Since $\sum_{k=i}^\infty \frac{1}{k(k+1)}$ converges, these visits take a finite total time a.s., and thus the $h$-transformed jump rates define an explosive Markov chain.
  
  We remark that \Cref{ex:hfactorial} is an extreme case: from a state $i$, the most likely transition produces an $h$-value of 0, and $h$-transforming causes this transition to disappear.
  Thus the entirety of the total jump rate, $q_i=i^2+i$, is reallocated to the transition from $i$ to $i+1$.
  This reflects the intuition that under the original chain, the expectation $\E_{i_0}(h(X_t))$ comes entirely from the relatively unlikely event that the chain makes only upward jumps until time $t$.
  
  For \Cref{ex:hSumOfFactorials,ex:PowersOfTwo}, the intuition is similar: $h$-transforming causes a preference for upward jumps instead of downward jumps, with total jump rates growing rapidly.
  In \Cref{ex:PowersOfTwo}, explicit calculation gives
  \begin{equation*}
    q^{(h;\,\text{\textandreference{Ex}{ex:PowersOfTwo}})}_{i,i+1} = 2i^2
    ,\quad
    q^{(h;\,\text{\textandreference{Ex}{ex:PowersOfTwo}})}_{i,i-1} = i^2
    ,
  \end{equation*}
  while in \Cref{ex:hSumOfFactorials} the asymptotics $h(i+1)/h(i) = i+o(i)$ as $i\to\infty$ leads to
  \begin{equation*}
    q^{(h;\,\text{\textandreference{Ex}{ex:hSumOfFactorials}})}_{i,i+1} = i^2(1+o(1))
    ,\quad
    q^{(h;\,\text{\textandreference{Ex}{ex:hSumOfFactorials}})}_{i,i-1} = i (1+o(1))
    .
  \end{equation*}
  Define $L(i) = 1/i$ for $i\geq 1$ and $L(0)=0$.
  Then in both cases we find the Lyapunov-type bounds $Q^{(h)}L(i) = -1+o(1)$ as $i\to\infty$, and in particular $Q^{(h)}L(i)\leq -\delta$ for all $i$ sufficiently large, where $\delta>0$.
  Then, writing $T_k$ for the first hitting time of $k\in S$, it follows that $\E_i^{(h)}(T_0\wedge T_k)\leq CL(i)$ for $k\geq i$, where $C<\infty$ does not depend on $k$.
  Taking $k\to\infty$, we have $\E_i^{(h)}(T_0\wedge\explosiontime)<CL(i)$ and $\P_i^{(h)}(T_0\wedge\explosiontime<\infty)=1$ for all $i$.
  On the other hand, $\lim\limits_{i\to\infty} q^{(h)}_{i,i-1}/q^{(h)}_{i,i+1} < 1/2$, so comparison with an asymmetric simple random walk shows that $\P^{(h)}_i(T_0<\infty)<1$.
  Thus $\P_i^{(h)}(\explosiontime<\infty)>0$ and the $h$-transformed chains are explosive, as required.
\end{proof}

\end{document}